\documentclass[11pt]{amsart}

\usepackage{microtype,tikz}
\usetikzlibrary{arrows.meta,calc}
\usepackage[margin=1in]{geometry}
\usepackage{lmodern}
\usepackage{amsmath,amssymb,amsthm,amsfonts,graphicx}
\usepackage[colorlinks=true, urlcolor=blue]{hyperref}
\usepackage{enumitem,xcolor}
\hypersetup{hidelinks}
\newcommand{\R}{\mathbb R}

\newtheorem{theorem}[subsection]{Theorem}
\newtheorem{lemma}[subsection]{Lemma}

\newtheorem{corollary}[subsection]{Corollary}
\theoremstyle{definition}

\theoremstyle{remark}
\newtheorem{remark}[subsection]{Remark}
\numberwithin{equation}{section}

\theoremstyle{definition}

\tikzset{strand/.style={line width=.84pt,line join=round,line cap=round},
 arrow/.style={-{Stealth[length=4.5pt,width=4.5pt]}},
 disk/.style={circle,draw,inner sep=1.6pt,minimum size=13pt,fill=white,thin}}
\begin{document}

\title{Surface projections and the Milnor conjecture}
\author{Vyacheslav Krushkal}
\address{Department of Mathematics, University of Virginia, Charlottesville, VA 22904}
\email{krushkal\char 64 virginia.edu}

\begin{abstract}
We give a geometric proof of the Milnor conjecture by extending
Seifert smoothing along the double curves of a projected surface in $4$-space.
The method also gives a bound for immersed surfaces in terms of their positive double points, 
and it shows that the genus forced by the inequality is already carried by a neighborhood of the knot and the lifted double curves.
With Freedman’s theorem on knots with trivial Alexander polynomial and Quinn’s smoothing theorem, this approach recovers a construction of an exotic $\mathbb R^4$ without the use of gauge theory or link homology.
\end{abstract}

\maketitle

\section{Introduction}
We introduce a geometric method for studying smooth surfaces in $4$-space by resolving the double curves of their projections to $3$-space. This gives a proof of the Milnor conjecture and, in combination with Freedman's work and four-dimensional smoothing theory, a geometric proof of the existence of exotic smooth structures on $\mathbb R^4$. 

Let $K\subset S^3=\partial B^4$ be a knot and $F$ a smooth,
compact, connected, oriented surface properly embedded in $B^4$ with $\partial F=K$. Let $g_4(K)$ denote the least genus of such surfaces and $g(K)$
be the Seifert genus. Given a planar diagram $D$ of $K$, let $w$ be its writhe and $r$ the number of simple closed curves in the oriented Seifert resolution of $D$.

\begin{theorem} \label{thm:main}  
For every such $F$ and every diagram $D$ of $K$,
\begin{equation}\label{eq:embedded}
2g(F)\; \ge\; w-r+1 .
\end{equation}
In particular, if $K$ is a positive knot, denoting by $S$ the canonical Seifert surface associated to its 
positive diagram, the genus of $S$ realizes equality, and $g(S)=g_4(K)$.
\end{theorem}

Recall that a knot is called positive if it admits a diagram with only positive
crossings. Its canonical Seifert surface $S$ for such a diagram has
$r$ disks and $w$ bands. Pushing its interior into the $4$-ball, \eqref{eq:embedded} implies
\[
g_4(K)=g_3(K)=g(S)=\frac{w-r+1}{2}.
\]
In particular, representing the $(p,q)$-torus knot for relatively prime $p,q>0$ as the closure of the braid
$(\sigma_1\cdots\sigma_{p-1})^q$, there are $p$ Seifert circles and
$q(p-1)$ crossings. This yields
the Milnor conjecture \cite{Milnor}, motivated by the study of singularities of complex hypersurfaces:
\begin{equation}\label{eq:milnor}
g_4(T_{p,q})=\frac{(p-1)(q-1)}{2}.
\end{equation}

Kronheimer and Mrowka proved \eqref{eq:milnor} using gauge theory
\cite{KM1,KM2}. Subsequent proofs used knot Floer homology
\cite{OS,Sarkar} and Rasmussen's invariant \cite{Ras} from Lee's
deformation of Khovanov homology \cite{Kh,Lee}. Positive knots were considered in \cite{Nak,Ras,Ru99}. Inequality \eqref{eq:embedded} is the
diagrammatic slice-Bennequin inequality \cite{Ru93, Ru99}, \cite[Lemma 1.C]{Shum}.

We give a direct geometric proof, based on the analysis of singularities of generic projections 
of smooth surfaces and resolutions of their double curves. 
For $F$ as above, consider a generic projection $\pi\colon F\to B^3$ to a three-ball, with a knot diagram $D=\pi(K)$ on $\partial B^3$.
Let $\Delta\subset B^3$ be the closure of the set of points in $B^3$ with at least two preimages (so it includes the branch points).
Let $C(D)$ denote the union of the circles obtained by the oriented Seifert smoothing of $D$, regarded as an unoriented $1$-manifold. The key technical result is the following resolution theorem.

\begin{theorem} \label{thm:resolution}
In any given neighborhood $N$ of $\Delta$ one can resolve $\pi(F)$ to a
smooth properly embedded surface $\Sigma\subset B^3$ such that
\begin{equation}\label{eq:resolution}
    \partial\Sigma=C(D),\qquad \chi(\Sigma)=\chi(F)+w ,
\end{equation}
and every component of $\Sigma$ meets $\partial B^3$.
The projected surface $\pi(F)$ is unchanged outside $N$.
\end{theorem}

\begin{proof}[Proof of Theorem~\ref{thm:main} assuming Theorem~\ref{thm:resolution}]
First we realize the prescribed diagram $D$ by an isotopy of $K$, extend the
isotopy to $F$, and take a generic projection, as in Section~\ref{sec:projections}. 
Each component of $\Sigma$
has boundary, so its Euler characteristic is at most $1$. Therefore
\begin{equation}\label{eq:short}
1-2g(F)+w=\chi(\Sigma)\le b_0(\Sigma)\le r .
\end{equation}
This proves \eqref{eq:embedded}. Note that equality implies that $\Sigma$ is
a union of $r$ disks.
\end{proof}

As we explain in Section \ref{sec:projections}, there is an easy way to get the genus bound for positive knots when the singular set $\Delta$ has no triple points. In the general case considered in Sections \ref{sec:local}, \ref{sec:path}, a key part of the proof of Theorem \ref{thm:resolution} is a choice of smoothings of double point arcs ensuring that every component of $\Sigma$ meets $\partial B^3$. In the absence of this condition, a resolution may contain disjoint $2$-spheres that affect the Euler characteristic. There is an interesting connection of the local smoothing rule and Bar-Natan's description of the third Reidemeister move in Khovanov homology \cite{BN}. The argument given here is forced by geometry, and is entirely in the framework of cut-and-paste topology of surfaces in the $3$-ball.

Our approach shows that, in fact, the genus bound is already obtained by the part of the surface in a neighborhood of the lift of the double curves union the knot.
Additionally, the analysis applies  immersed surfaces and gives the unknotting number of torus knots.
As above, let $D$ be a diagram of $K$, with writhe $w$ and $r$ Seifert circles. The following statement, proved in Sections \ref{sec:immersed}, \ref{sec:genus}, summarizes these extensions.
\begin{theorem}\label{thm:extensions} \
\begin{enumerate}[leftmargin=2.2em]
\item[(a)] Let $F$ be a compact connected oriented surface generically immersed in $B^4$ with $\partial F=K$, whose only singularities are transverse double points, $p_+$ of them positive. Then $2g(F)+2p_+\ge w-r+1$.
\item[(b)] Let $F$ be embedded as in Theorem \ref{thm:main}, with a generic projection $\pi$, and let $P_0\subset F$ be a regular neighborhood of the component of $K\cup\pi^{-1}(\Delta)$ which contains $K$. Then $2g(P_0)\ge w-r+1$. In particular, if $F$ is a surface of minimal genus for a positive knot, then the complement of $P_0$ in $F$ is a union of disks.
\end{enumerate}
\end{theorem}

An application of our methods (alternative to prior proofs relying on gauge theory, Floer theory or link homology) to a construction of an exotic ${\mathbb R}^4$ is given in Section \ref{sec:applications}.

{\bf Acknowledgements.} This work was supported in part by NSF grant DMS-2405044, Renaissance Philanthropy’s AI for Math Seed Grant, and by Logical Intelligence.

{\bf Historical notes and AI disclosure.} The projection approach of this paper goes back to my 2012 preprint \cite{K12}, subsequently withdrawn. In follow-up notes \cite{Notes}, dated November 2012, I developed an approach based on homological properties of Seifert solids $M$ bounded by $S\cup F$ and formulated a sufficient condition: the existience of Dehn fillings arising at triple points so that the map $H_1(S)\to H_1(M)$ is injective. A subtle combinatorial proof ensuring the existence of such Dehn filling slopes (and therefore completing a proof of the Milnor conjecture) was obtained in discussions with ChatGPT Astra 6.3 in December 2026. Both the original notes \cite{Notes} and this combinatorial argument are available at \cite{Notes}. The proof presented in this paper is a more streamlined reformulation of these ideas, phrased directly in terms of resolutions of a projection of a slice surface, developed with ChatGPT Astra 6.3. Both ChatGPT 6.3 and Fable 5.2 were used for finalizing the results and editing the paper.

A Lean~4 formalization of Theorem~\ref{thm:main} is available in
\cite{KrLean}. It uses a movie formulation of the projection argument
and proves the parity assertion of Lemma~\ref{lem:parity} by counting
marked ends. The construction of a movie from a smooth filling and
the formalization of Seifert's algorithm use
\emph{Quantum topology in Lean}~\cite{QTLean}. 
I used OpenAI’s ChatGPT and Codex to generate and revise the Lean 4 proof scripts for Theorem 1.1 and to compare the formal statement with the one given here.

\section{Generic projections of slice surfaces.} \label{sec:projections}

This section introduces the geometric context for the proof of Theorem~\ref{thm:main}. 
Generic projections are discussed in general, and to illustrate this approach, a proof of the genus bound for positive knots is
given in the special case when a generic projection does not have triple points. The analysis needed for the proof of Theorem \ref{thm:main} in the general case is given in Sections \ref{sec:local}, \ref{sec:path}.

The surface $S$ produced by the classical Seifert algorithm 
has a handle
decomposition relative to its boundary $K$ as follows: $S=K \times [0,\epsilon]\cup 1$-handles $\cup\,  2$-handles, where the $1$-handles
are given by the twisted bands associated to the knot crossings and the $2$-handles are the disks bounded by the oriented smoothings.

Let $F$ be a smooth orientable surface bounded by the knot $K$ in the $4$-ball. Consider the pair $(F, K)$ as a subset of 
$({\mathbb R}^4_+,\partial  {\mathbb R}^4_+)$; to be concrete denote the coordinates in ${\mathbb R}^4_+$ 
by $\{ x_i\} $, where $x_1 \geq 0$. Let ${\pi}$ denote the orthogonal projection ${\mathbb R}^4_+\longrightarrow {\mathbb R}^3_+$
onto the $3$-dimensional half-space $\{x_1, x_2, x_3; x_1\geq 0\}$. Moving the pair $(F,K)$ by an isotopy if necessary, one may assume
that the restriction ${\pi}|_{\partial {\mathbb R}^4_+}$ maps $K$ to the given diagram $D$ in the plane ${\mathbb R}^2_{x_2, x_3}=\partial
{\mathbb R}^3_+$.
Accordingly, in the rest of the paper $B^3$ stands for the half-space ${\mathbb R}^3_+$ and $\partial B^3$ for the plane $\partial{\mathbb R}^3_+$. We also assume that $F$ is a product near the boundary, so that near $\partial{\mathbb R}^3_+$ the projection $\pi(F)$ is the product of the diagram with an interval.

\begin{figure}[ht]
\includegraphics[height=2.5cm]{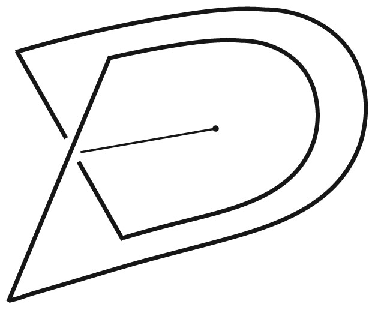} 
\caption{A neighborhood of an arc ending at a branch point}
\label{branch point figure}
\end{figure}

Moving $F$ by a further isotopy if necessary, one may assume ${\pi}$ is a generic projection of $F$ onto ${\mathbb R}^3_+$.
The singularities of ${\pi}(F)$ consist of double points (locally modeled on two coordinate planes intersecting in $3$-space), triple points
(modeled on the intersection of all three coordinate planes at the origin), and branch points (or Whitney umbrellas, with a local model $(u, v) \mapsto (u, v^2, uv)$). The neighborhood of a surface near 
a branch point is modeled on the cone on the figure $8$ curve, figure \ref{branch point figure}. Such generic projections of surfaces
have been used to study closed knotted surfaces in ${\mathbb R}^4$, see \cite{CS}.

Overall, the singular set is a graph embedded in $3$-space: its vertices of degree one are the crossings of the knot diagram and branch points; additionally there may be vertices of degree 6 corresponding to triple points. 
Consider the coordinate $x_4$ as a fixed height function, giving an ordering (``over-/under-crossing'') to the two sheets at each double point.
Each branch point then comes with a sign: $+$ or $-$ depending on whether the surface is locally a cone on the positive (as in figure \ref{branch point figure})
or negative figure $8$ curve. The lift to the embedded surface $F$ of a neighborhood of a branch point is a disk. If an embedded
double point arc connects two branch points, the lift of its neighborhood to $F$ consists of two such disks in $F$ glued along
two intervals in their boundaries. If the two branch points have opposite sign this is an annulus; otherwise this is a M\"{o}bius band.
Therefore, since $F$ is orientable the double point arcs cannot join two branch points of the same sign. Similarly, 
the double point arcs with endpoints in $\partial {\mathbb R}^3_+$ (corresponding to the crossings of $K$) cannot join crossings
of the same sign. In particular, if the diagram is positive, each such arc has only one boundary point in  $\partial {\mathbb R}^3_+$; 
the other boundary point of it is a (positive) branch point.

\subsection{Structure of the critical set} \label{structure of the critical set}
To summarize, for a positive diagram the singular set of ${\pi}(F)$ consists of a collection ${\mathcal A}$ of arcs joining branch points of opposite signs
and also arcs joining knot crossings to branch points, and a collection ${\mathcal C}$ of closed curves. 
These arcs and curves may have self-intersections as well as intersections among themselves due to the presence of triple points.

First assume there are no triple points. Consider a neighborhood of an arc $A$ joining a knot crossing to a branch point, pictured in Figure \ref{branch point figure}. Its lift to $F$ is a disk $D$.
The collection of these disjoint, embedded disks $D$ in $F$ may be thought of as $1$-handles attached to $K\times [0,\epsilon]$; the result
$F':= (K\times [0,\epsilon]\cup 1$-handles$)$ is a subsurface of $F$. Note that the topology of the Seifert surface $S$ is encoded by
the attaching maps of its $1$-handles in the handle decomposition which arises from the planar knot diagram. The attaching maps of the $1$-handles $D$
precisely match them, so abstractly $(K\times [0,\epsilon]\cup 1$-handles$)$ in both contexts are diffeomorphic surfaces with boundary,
of genus $g\,=\,$genus of the Seifert surface $S$. It follows that genus$(F)\geq$ genus$(S)$. The analysis of the general case, with triple points, is much more delicate and is given in the next two sections. In the general case, the genus is still carried by the lift of a nighborhood of the double curve arcs union the knot, see Section \ref{sec:genus}.

\section{Resolving a projection}\label{sec:local}

\subsection{Ends of double curves}\label{sec:ends}
We continue the analysis of projections from the previous section. Consider standard orientations of $\R^3_+$, $\R^4_+$, and standard induced orientations of boundaries. 
Remove small $3$-balls around the branch points and triple points. This deletes from $F$
one disk at each branch point and three disks at each triple point, leaving
a connected surface $F^\circ$. The remaining double curves form a
compact $1$-manifold; its boundary consists of crossings on one of the small spheres or on
$\partial B^3$; they will be called {\em ends} of double intervals. The knot $K$ also carries an orientation; on the small
spheres consider the orientations of the strands induced as the boundary of the deleted
disks.

Consider a normal vector at each end pointing into the interval, so it points outward on a small sphere and inward on $\partial B^3$. A crossing on one of these spheres is {\em positive} if this normal vector, followed by the tangent vectors to the higher and to the lower oriented strands,
in that order, is a positively oriented frame in $\R^3$. We assign labels $0,1$ to smoothings as follows: give the oriented smoothing
label $0$ at a positive crossing and $1$ at a negative crossing, and
give the other smoothing the other label. Reversing any one of the strand
orientations interchanges both the sign and the oriented choice, so the labels
are independent of the strand orientations.
\begin{figure}[htb]
\centering
\begin{tikzpicture}[x=9mm,y=9mm,font=\small]
\begin{scope}
 \draw[strand] (0,-.74)--(0,-.13);
 \draw[strand,arrow] (0,.13)--(0,.74);
 \draw[strand,arrow] (-.74,0)--(.74,0);
 \node at (0,-1.08) {positive crossing};
\end{scope}
\begin{scope}[shift={(3.75,0)}]
 \draw[strand,arrow] (-.74,0)--(-.53,0) to[out=0,in=-90] (0,.53)--(0,.74);
 \draw[strand,arrow] (0,-.74)--(0,-.53) to[out=90,in=180] (.53,0)--(.74,0);
 \node at (0,-1.08) {label $0$};
\end{scope}
\begin{scope}[shift={(7.05,0)}]
 \draw[strand] (-.74,0)--(-.53,0) to[out=0,in=90] (0,-.53)--(0,-.74);
 \draw[strand] (0,.74)--(0,.53) to[out=-90,in=180] (.53,0)--(.74,0);
 \node at (0,-1.08) {label $1$};
\end{scope}
\begin{scope}[shift={(10.8,0)}]
 \foreach \i in {-1,1} {
  \draw[strand,arrow] (.74*\i,0)--(.15*\i,0);
  \draw[strand,arrow] (0,.15*\i)--(0,.74*\i);
 }
 \node at (0,-1.08) {a free crossing};
\end{scope}
\end{tikzpicture}
\caption{The first
three pictures define the labels. The picture on the right will be used in Section \ref{sec:path}, there arrows are chosen
on the four rays independently. Both smoothings join an incoming arrow to an
outgoing one.}\label{fig:smooth}
\end{figure}
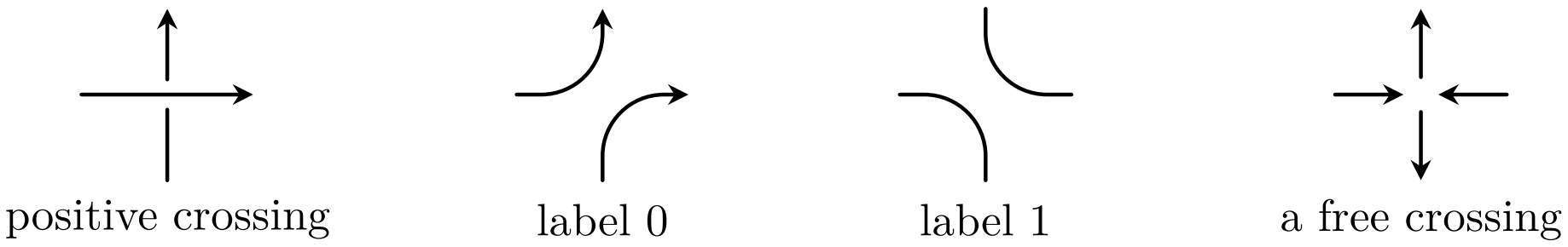

The following statement summarizes the relation between the signs and the labels at the two endpoints of each interval of double points.

\begin{lemma}\label{lem:ends}
The two ends of an interval have opposite signs. A smoothing extends (as a product)
along the interval if and only if its end labels are complementary.
Either smoothing extends around a circle of double points. If there are $b_\pm$ positive, respectively negative
branch points, then
\begin{equation}\label{eq:branch}
b_+-b_-=w .
\end{equation}
\end{lemma}

To prove the first two statements, note that along a double interval the projection is a product: the higher and the lower sheets are two strips crossing along the interval. Fix a direction along the interval, and in each transverse disk orient the two strands so that the vector pointing in this direction, followed by the tangent vector to a strand, gives the orientation of its sheet. At either end of the interval this agrees with the orientations of the strands chosen above, up to reversing both strands simultaneously, which changes neither the sign of the crossing nor the oriented smoothing. The normal vectors pointing into the interval at its two ends are opposite to each other. Therefore the two ends have opposite signs. The oriented smoothing extends as a product along the interval, and by the definition of the labels it has label $0$ at the positive end and label $1$ at the negative end. The other smoothing also extends as a product, with the two remaining labels. Along a circle of double points the higher and the lower sheets are distinguished all the way around, and each of them is two-sided. So each of the four local sheets meeting along the circle returns to itself, and either smoothing extends around the circle.

The last statement is proved by summing the signs over all ends. The overall sum is zero. The knot projected to $\partial B^3$ contributes
$-w$ according to the inward normal convention. On the sphere around each triple point each pair of
circles have constant height order and algebraic intersection zero.
Taking into account the spheres around the branch points gives \eqref{eq:branch}.

\subsection{Fixed smoothings}\label{sec:fixed}
We fix the oriented smoothing (with respect to the orientations induced by the original orientation of $F$) at the outside sphere $\partial B^3$ and at each branch point.
The figure eight curve on each branch sphere is resolved into two circles.
By convention, we fill them by two disks at a positive branch point and by an annulus at a
negative branch point. These fillings are done ambiently, in the small $3$-ball neighborhoods of the original branch points. Thus the change in Euler characteristic, compared to $F$, at a branch
is its sign. In particular, at a (negative) branch with label $1$
the two smoothed arcs lie on the two boundary circles of a single annulus.
This will be important at a later stage when we change the smoothings.

\begin{figure}[ht]
\includegraphics[height=4cm]{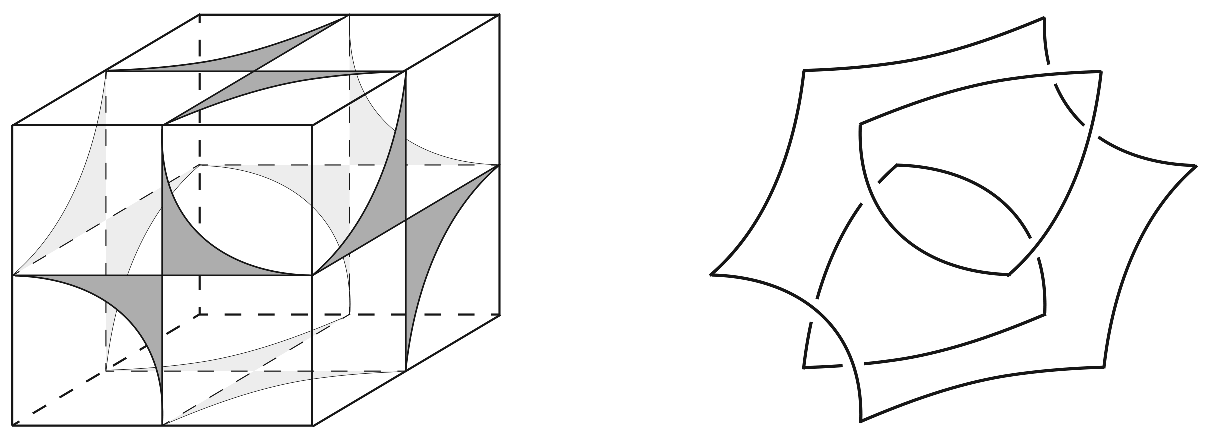} 
\caption{A cube neighborhood of a triple point (left) and the three curves formed
by a smoothing (right).}
\label{fig:3curves}
\end{figure}

\subsection{The triple point sphere}\label{sec:triple}
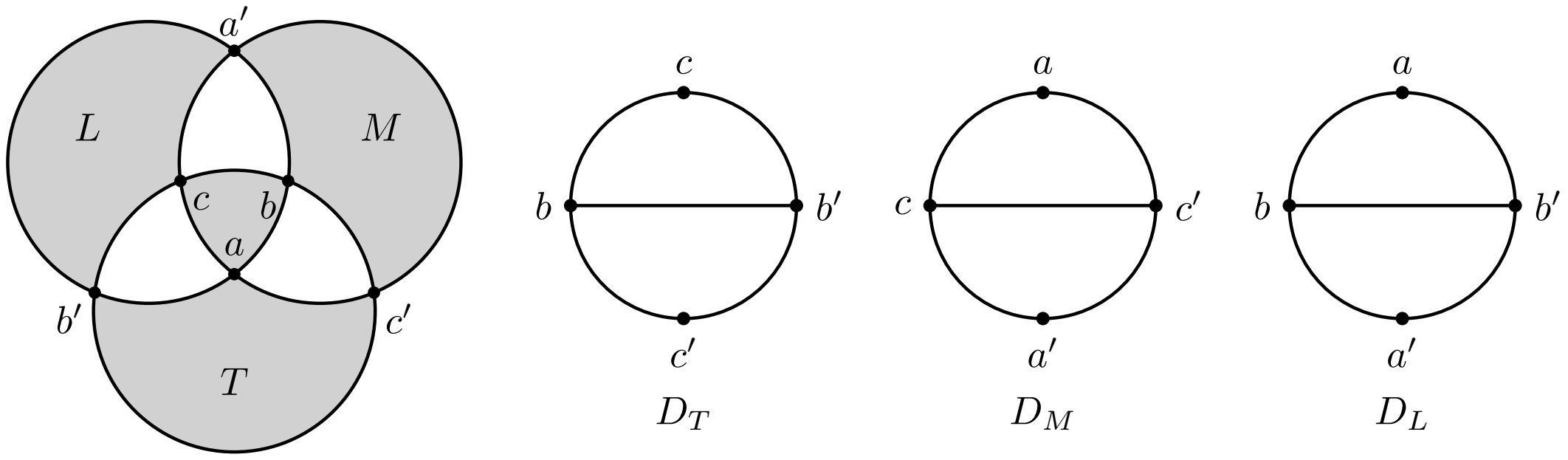
\begin{figure}[htb]
\centering
\begin{tikzpicture}[x=11.5mm,y=11.5mm,font=\small,line join=round]
\begin{scope}[scale=.93]
 \coordinate (L) at (150:.83);
 \coordinate (M) at (30:.83);
 \coordinate (T) at (270:.83);
 \fill[black!18,even odd rule] (L) circle (1.18) (M) circle (1.18) (T) circle (1.18);
 \foreach \k in {L,M,T}
   \draw[strand] (\k) circle (1.18);
 \foreach \ang/\rad in {90/1.3508,210/1.3508,330/1.3508,270/.5208,30/.5208,150/.5208}
   \fill (\ang:\rad) circle (1.7pt);
 \node at (150:1.42) {$L$};
 \node at (30:1.42) {$M$};
 \node at (270:1.42) {$T$};
 \node[above] at (90:1.3508) {$a'$};
 \node[below left=-1pt] at (210:1.3508) {$b'$};
 \node[below right=-1pt] at (330:1.3508) {$c'$};
 \node at ($(270:.5208)+(0,.23)$) {$a$};
 \node at ($(30:.5208)+(-.17,-.2)$) {$b$};
 \node at ($(150:.5208)+(.17,-.17)$) {$c$};
\end{scope}
\foreach \xs/\nm/\lf/\rt/\tp/\bt in {3.5/T/b/b'/c/c', 6.3/M/c/c'/a/a', 9.1/L/b/b'/a/a'} {
\begin{scope}[shift={(\xs,.05)}]
 \draw[strand] (0,0) circle (.88);
 \draw[strand] (-.88,0)--(.88,0);
 \foreach \ang in {0,90,180,270}
   \fill (\ang:.88) circle (1.7pt);
 \node[left=1pt] at (-.88,0) {$\lf$};
 \node[right=1pt] at (.88,0) {$\rt$};
 \node[above=1pt] at (0,.88) {$\tp$};
 \node[below=1pt] at (0,-.88) {$\bt$};
 \node at (0,-1.62) {$D_{\nm}$};
\end{scope}}
\end{tikzpicture}
\caption{Left: the three circles on the triple point sphere, seen from outside, and the four shaded triangles. Right: the six half-disks in the ball. For example, the shaded triangle $\{a,b,c\}$ and the half-disk $\{b,b',c\}$, the upper half of $D_T$, have the common side $bc$.}\label{fig:triangles}
\end{figure}

Consider the top, middle and lowest
sheets in a neighborhood of a triple point, and denote by $T,M,L$ the circles of their intersection with the sphere boundary of a small $3$-ball neighborhood of the triple point. A neighborhood in the shape of a cube is illustrated, together with a choice of a smoothing, in Figure \ref{fig:3curves}, where the three (unlabeled) sheets are the three coordinate planes. The three curves formed by the smoothings are shown on the right. Another illustration is given in Figure \ref{fig:triangles}.

In the local model, the three sheets are the coordinate planes, and we denote by $D_T,D_M,D_L$ the disks in which they meet the small ball. Then $T,M,L$ are great circles; they divide the sphere into eight triangles, one in each octant. There are three opposite pairs of crossings,
\[
A=M\cap L=\{a,a'\},\qquad B=T\cap L=\{b,b'\},\qquad C=T\cap M=\{c,c'\},
\]
a total of $6$ ends. They divide $T\cup M\cup L$ into twelve arcs. Each arc joins two ends which are not opposite to each other, and it is a side of two triangles. As in Section~\ref{sec:ends} the sphere is oriented using the outward normal, and in the figures it is seen from outside.

{\bf A choice of 10 smoothings at a triple point.}
A smoothing of the six crossings is determined by the set $H$ of ends labeled $1$. Before imposing any conditions, there are $2^6=64$ choices. Twenty of these smoothings with three labels of each kind ($0$ and $1$) were classified by Karimi-Kim-Kindred-Miller-Naylor in \cite[Section 4.2]{KKKMN} in their work on spanning solids. Twelve of them giving three circles are those in cases (1), (3) and (4) of their classification. In \eqref{eq:rule} we will select ten of these smoothings. To motivate the rule, we have the following requirements.
\begin{enumerate}
\item\label{1} The original oriented smoothing of $F$ should satisfy our local rule.
\item\label{2} Every allowed smoothing produces exactly three circles, so that they can be filled in with three disks; then a smoothing at a triple point does not change the Euler characteristic.
\item\label{3} In Section~\ref{sec:path} we will move a label $1$ from one end on the sphere to another one. Regard the three ends in $H$ as the vertices of a triangle. Removing a label $1$ leaves a side of this triangle, and to put the label back at a different end we need another allowed triangle with the same side. We require that each side belongs to an even number of allowed triangles.
\end{enumerate}

{\bf Shaded triangles.} Consider the checkerboard coloring of the triangle in Figure \ref{fig:triangles}. 
At each of 6 ends, one of the two smoothings follows the corners of the two shaded triangles, and the other one follows the corners of the two unshaded triangles.

\begin{lemma}\label{lem:shading}
The smoothing which follows the shaded corners has label $0$ at the ends in $A$ and in $C$, and label $1$ at the ends in $B$. Therefore the smoothing $H=B$ consists of four circles, the boundaries of the shaded triangles with the corners rounded, and the smoothing $H=A\cup C$ consists of four circles, the boundaries of the unshaded triangles.
\end{lemma}

\begin{proof}
Consider a corner of a shaded triangle, and orient the two strands at this crossing as parts of the positively oriented boundary of the triangle. One of them arrives at the corner and the other one leaves it, so the oriented smoothing for these orientations follows the corner. Since the boundary turns to the left, the tangent vector to the arriving strand followed by the tangent vector to the leaving strand is a positive basis of the tangent plane of the sphere. The boundary of the triangle turns from $T$ to $M$ at its corner in $C$, from $M$ to $L$ at its corner in $A$, and from $L$ to $T$ at its corner in $B$. In the first two cases the arriving strand is the higher one, so by the definition in Section~\ref{sec:ends} the crossing is positive and the oriented smoothing has label $0$. In the third case the arriving strand is the lower one, the crossing is negative, and the label is $1$. This proves the first statement.

So the smoothing for $H=B$ follows the corners of the shaded triangles at all six ends, and its circles are the boundaries of the four shaded triangles. The smoothing $H=A\cup C$ has the other label at every end, so it follows the corners of the unshaded triangles.
\end{proof}

\begin{figure}[htb]
\centering
\begin{tikzpicture}[x=0.767cm,y=0.767cm,line cap=round,line join=round]
\begin{scope}[shift={(3.325,0.000)}]
\draw[black!30,line width=.3pt] (-0.000,-0.600) circle (1.000);
\draw[black!30,line width=.3pt] (0.520,0.300) circle (1.000);
\draw[black!30,line width=.3pt] (-0.520,0.300) circle (1.000);
\draw[black,line width=0.80pt] (-0.950,-0.912) arc (198.17:341.83:1.000) .. controls (0.995,-0.776) and (0.821,-0.664) .. (0.680,-0.687) arc (279.21:258.17:1.000) .. controls (0.175,-0.650) and (0.165,-0.443) .. (0.255,-0.332) arc (320.79:339.21:1.000) .. controls (0.466,0.079) and (0.301,0.364) .. (0.160,0.387) arc (80.79:99.21:1.000) .. controls (-0.301,0.364) and (-0.475,0.476) .. (-0.430,0.612) arc (161.83:140.79:1.000) .. controls (-0.165,1.043) and (-0.175,1.250) .. (-0.315,1.279) arc (78.17:221.83:1.000) .. controls (-1.170,-0.473) and (-0.995,-0.776) .. (-0.950,-0.912) -- cycle;
\draw[blue!80!black,line width=0.80pt] (-0.745,0.067) arc (138.17:159.21:1.000) .. controls (-0.986,-0.379) and (-0.821,-0.664) .. (-0.680,-0.687) arc (260.79:281.83:1.000) .. controls (-0.175,-0.650) and (-0.165,-0.443) .. (-0.255,-0.332) arc (219.21:200.79:1.000) .. controls (-0.466,0.079) and (-0.650,0.173) .. (-0.745,0.067) -- cycle;
\draw[red!80!black,line width=0.80pt] (0.935,-0.245) arc (20.79:41.83:1.000) .. controls (0.650,0.173) and (0.475,0.476) .. (0.430,0.612) arc (378.17:399.21:1.000) .. controls (0.165,1.043) and (0.175,1.250) .. (0.315,1.279) arc (461.83:318.17:1.000) .. controls (1.170,-0.473) and (0.986,-0.379) .. (0.935,-0.245) -- cycle;
\fill (-0.000,-0.554) circle (1.35pt);
\fill (0.480,0.277) circle (1.35pt);
\fill (-0.480,0.277) circle (1.35pt);
\node[font=\footnotesize] at (0,-2.030) {$\{a,b,c\}$};
\end{scope}
\begin{scope}[shift={(6.649,0.000)}]
\draw[black!30,line width=.3pt] (-0.000,-0.600) circle (1.000);
\draw[black!30,line width=.3pt] (0.520,0.300) circle (1.000);
\draw[black!30,line width=.3pt] (-0.520,0.300) circle (1.000);
\draw[black,line width=0.80pt] (-0.950,-0.912) arc (198.17:341.83:1.000) .. controls (0.995,-0.776) and (1.170,-0.473) .. (1.265,-0.367) arc (318.17:461.83:1.000) .. controls (0.175,1.250) and (0.165,1.043) .. (0.255,0.932) arc (399.21:378.17:1.000) .. controls (0.475,0.476) and (0.301,0.364) .. (0.160,0.387) arc (80.79:99.21:1.000) .. controls (-0.301,0.364) and (-0.466,0.079) .. (-0.415,-0.055) arc (200.79:219.21:1.000) .. controls (-0.165,-0.443) and (-0.175,-0.650) .. (-0.315,-0.679) arc (281.83:260.79:1.000) .. controls (-0.821,-0.664) and (-0.995,-0.776) .. (-0.950,-0.912) -- cycle;
\draw[blue!80!black,line width=0.80pt] (-0.745,0.067) arc (138.17:159.21:1.000) .. controls (-0.986,-0.379) and (-1.170,-0.473) .. (-1.265,-0.367) arc (221.83:78.17:1.000) .. controls (-0.175,1.250) and (-0.165,1.043) .. (-0.255,0.932) arc (140.79:161.83:1.000) .. controls (-0.475,0.476) and (-0.650,0.173) .. (-0.745,0.067) -- cycle;
\draw[red!80!black,line width=0.80pt] (0.935,-0.245) arc (20.79:41.83:1.000) .. controls (0.650,0.173) and (0.466,0.079) .. (0.415,-0.055) arc (339.21:320.79:1.000) .. controls (0.165,-0.443) and (0.175,-0.650) .. (0.315,-0.679) arc (258.17:279.21:1.000) .. controls (0.821,-0.664) and (0.986,-0.379) .. (0.935,-0.245) -- cycle;
\fill (-0.000,-0.554) circle (1.35pt);
\fill (-1.000,-0.577) circle (1.35pt);
\fill (1.000,-0.577) circle (1.35pt);
\node[font=\footnotesize] at (0,-2.030) {$\{a,b',c'\}$};
\end{scope}
\begin{scope}[shift={(9.974,0.000)}]
\draw[black!30,line width=.3pt] (-0.000,-0.600) circle (1.000);
\draw[black!30,line width=.3pt] (0.520,0.300) circle (1.000);
\draw[black!30,line width=.3pt] (-0.520,0.300) circle (1.000);
\draw[black,line width=0.80pt] (-0.745,0.067) arc (138.17:159.21:1.000) .. controls (-0.986,-0.379) and (-0.821,-0.664) .. (-0.680,-0.687) arc (260.79:281.83:1.000) .. controls (-0.175,-0.650) and (0.175,-0.650) .. (0.315,-0.679) arc (258.17:279.21:1.000) .. controls (0.821,-0.664) and (0.986,-0.379) .. (0.935,-0.245) arc (20.79:41.83:1.000) .. controls (0.650,0.173) and (0.475,0.476) .. (0.430,0.612) arc (378.17:399.21:1.000) .. controls (0.165,1.043) and (-0.165,1.043) .. (-0.255,0.932) arc (140.79:161.83:1.000) .. controls (-0.475,0.476) and (-0.650,0.173) .. (-0.745,0.067) -- cycle;
\draw[blue!80!black,line width=0.80pt] (-0.950,-0.912) arc (198.17:341.83:1.000) .. controls (0.995,-0.776) and (1.170,-0.473) .. (1.265,-0.367) arc (318.17:461.83:1.000) .. controls (0.175,1.250) and (-0.175,1.250) .. (-0.315,1.279) arc (78.17:221.83:1.000) .. controls (-1.170,-0.473) and (-0.995,-0.776) .. (-0.950,-0.912) -- cycle;
\draw[red!80!black,line width=0.80pt] (0.160,0.387) arc (80.79:99.21:1.000) .. controls (-0.301,0.364) and (-0.466,0.079) .. (-0.415,-0.055) arc (200.79:219.21:1.000) .. controls (-0.165,-0.443) and (0.165,-0.443) .. (0.255,-0.332) arc (320.79:339.21:1.000) .. controls (0.466,0.079) and (0.301,0.364) .. (0.160,0.387) -- cycle;
\fill (0.000,1.154) circle (1.35pt);
\fill (0.480,0.277) circle (1.35pt);
\fill (1.000,-0.577) circle (1.35pt);
\node[font=\footnotesize] at (0,-2.030) {$\{a',b,c'\}$};
\end{scope}
\begin{scope}[shift={(13.299,0.000)}]
\draw[black!30,line width=.3pt] (-0.000,-0.600) circle (1.000);
\draw[black!30,line width=.3pt] (0.520,0.300) circle (1.000);
\draw[black!30,line width=.3pt] (-0.520,0.300) circle (1.000);
\draw[black,line width=0.80pt] (-0.745,0.067) arc (138.17:159.21:1.000) .. controls (-0.986,-0.379) and (-1.170,-0.473) .. (-1.265,-0.367) arc (221.83:78.17:1.000) .. controls (-0.175,1.250) and (0.175,1.250) .. (0.315,1.279) arc (461.83:318.17:1.000) .. controls (1.170,-0.473) and (0.986,-0.379) .. (0.935,-0.245) arc (20.79:41.83:1.000) .. controls (0.650,0.173) and (0.466,0.079) .. (0.415,-0.055) arc (339.21:320.79:1.000) .. controls (0.165,-0.443) and (-0.165,-0.443) .. (-0.255,-0.332) arc (219.21:200.79:1.000) .. controls (-0.466,0.079) and (-0.650,0.173) .. (-0.745,0.067) -- cycle;
\draw[blue!80!black,line width=0.80pt] (-0.950,-0.912) arc (198.17:341.83:1.000) .. controls (0.995,-0.776) and (0.821,-0.664) .. (0.680,-0.687) arc (279.21:258.17:1.000) .. controls (0.175,-0.650) and (-0.175,-0.650) .. (-0.315,-0.679) arc (281.83:260.79:1.000) .. controls (-0.821,-0.664) and (-0.995,-0.776) .. (-0.950,-0.912) -- cycle;
\draw[red!80!black,line width=0.80pt] (0.160,0.387) arc (80.79:99.21:1.000) .. controls (-0.301,0.364) and (-0.475,0.476) .. (-0.430,0.612) arc (161.83:140.79:1.000) .. controls (-0.165,1.043) and (0.165,1.043) .. (0.255,0.932) arc (399.21:378.17:1.000) .. controls (0.475,0.476) and (0.301,0.364) .. (0.160,0.387) -- cycle;
\fill (0.000,1.154) circle (1.35pt);
\fill (-1.000,-0.577) circle (1.35pt);
\fill (-0.480,0.277) circle (1.35pt);
\node[font=\footnotesize] at (0,-2.030) {$\{a',b',c\}$};
\end{scope}
\begin{scope}[shift={(0.000,-4.751)}]
\draw[black!30,line width=.3pt] (-0.000,-0.600) circle (1.000);
\draw[black!30,line width=.3pt] (0.520,0.300) circle (1.000);
\draw[black!30,line width=.3pt] (-0.520,0.300) circle (1.000);
\draw[black,line width=0.80pt] (-0.745,0.067) arc (138.17:159.21:1.000) .. controls (-0.986,-0.379) and (-1.170,-0.473) .. (-1.265,-0.367) arc (221.83:78.17:1.000) .. controls (-0.175,1.250) and (-0.165,1.043) .. (-0.255,0.932) arc (140.79:161.83:1.000) .. controls (-0.475,0.476) and (-0.301,0.364) .. (-0.160,0.387) arc (99.21:80.79:1.000) .. controls (0.301,0.364) and (0.466,0.079) .. (0.415,-0.055) arc (339.21:320.79:1.000) .. controls (0.165,-0.443) and (-0.165,-0.443) .. (-0.255,-0.332) arc (219.21:200.79:1.000) .. controls (-0.466,0.079) and (-0.650,0.173) .. (-0.745,0.067) -- cycle;
\draw[blue!80!black,line width=0.80pt] (-0.950,-0.912) arc (198.17:341.83:1.000) .. controls (0.995,-0.776) and (0.821,-0.664) .. (0.680,-0.687) arc (279.21:258.17:1.000) .. controls (0.175,-0.650) and (-0.175,-0.650) .. (-0.315,-0.679) arc (281.83:260.79:1.000) .. controls (-0.821,-0.664) and (-0.995,-0.776) .. (-0.950,-0.912) -- cycle;
\draw[red!80!black,line width=0.80pt] (0.935,-0.245) arc (20.79:41.83:1.000) .. controls (0.650,0.173) and (0.475,0.476) .. (0.430,0.612) arc (378.17:399.21:1.000) .. controls (0.165,1.043) and (0.175,1.250) .. (0.315,1.279) arc (461.83:318.17:1.000) .. controls (1.170,-0.473) and (0.986,-0.379) .. (0.935,-0.245) -- cycle;
\fill (0.480,0.277) circle (1.35pt);
\fill (-1.000,-0.577) circle (1.35pt);
\fill (-0.480,0.277) circle (1.35pt);
\node[font=\footnotesize] at (0,-2.030) {$\{b,b',c\}$};
\end{scope}
\begin{scope}[shift={(3.325,-4.751)}]
\draw[black!30,line width=.3pt] (-0.000,-0.600) circle (1.000);
\draw[black!30,line width=.3pt] (0.520,0.300) circle (1.000);
\draw[black!30,line width=.3pt] (-0.520,0.300) circle (1.000);
\draw[black,line width=0.80pt] (-0.950,-0.912) arc (198.17:341.83:1.000) .. controls (0.995,-0.776) and (1.170,-0.473) .. (1.265,-0.367) arc (318.17:461.83:1.000) .. controls (0.175,1.250) and (0.165,1.043) .. (0.255,0.932) arc (399.21:378.17:1.000) .. controls (0.475,0.476) and (0.650,0.173) .. (0.745,0.067) arc (41.83:20.79:1.000) .. controls (0.986,-0.379) and (0.821,-0.664) .. (0.680,-0.687) arc (279.21:258.17:1.000) .. controls (0.175,-0.650) and (-0.175,-0.650) .. (-0.315,-0.679) arc (281.83:260.79:1.000) .. controls (-0.821,-0.664) and (-0.995,-0.776) .. (-0.950,-0.912) -- cycle;
\draw[blue!80!black,line width=0.80pt] (-0.745,0.067) arc (138.17:159.21:1.000) .. controls (-0.986,-0.379) and (-1.170,-0.473) .. (-1.265,-0.367) arc (221.83:78.17:1.000) .. controls (-0.175,1.250) and (-0.165,1.043) .. (-0.255,0.932) arc (140.79:161.83:1.000) .. controls (-0.475,0.476) and (-0.650,0.173) .. (-0.745,0.067) -- cycle;
\draw[red!80!black,line width=0.80pt] (0.160,0.387) arc (80.79:99.21:1.000) .. controls (-0.301,0.364) and (-0.466,0.079) .. (-0.415,-0.055) arc (200.79:219.21:1.000) .. controls (-0.165,-0.443) and (0.165,-0.443) .. (0.255,-0.332) arc (320.79:339.21:1.000) .. controls (0.466,0.079) and (0.301,0.364) .. (0.160,0.387) -- cycle;
\fill (0.480,0.277) circle (1.35pt);
\fill (-1.000,-0.577) circle (1.35pt);
\fill (1.000,-0.577) circle (1.35pt);
\node[font=\footnotesize] at (0,-2.030) {$\{b,b',c'\}$};
\end{scope}
\begin{scope}[shift={(6.649,-4.751)}]
\draw[black!30,line width=.3pt] (-0.000,-0.600) circle (1.000);
\draw[black!30,line width=.3pt] (0.520,0.300) circle (1.000);
\draw[black!30,line width=.3pt] (-0.520,0.300) circle (1.000);
\draw[black,line width=0.80pt] (-0.950,-0.912) arc (198.17:341.83:1.000) .. controls (0.995,-0.776) and (0.821,-0.664) .. (0.680,-0.687) arc (279.21:258.17:1.000) .. controls (0.175,-0.650) and (0.165,-0.443) .. (0.255,-0.332) arc (320.79:339.21:1.000) .. controls (0.466,0.079) and (0.301,0.364) .. (0.160,0.387) arc (80.79:99.21:1.000) .. controls (-0.301,0.364) and (-0.466,0.079) .. (-0.415,-0.055) arc (200.79:219.21:1.000) .. controls (-0.165,-0.443) and (-0.175,-0.650) .. (-0.315,-0.679) arc (281.83:260.79:1.000) .. controls (-0.821,-0.664) and (-0.995,-0.776) .. (-0.950,-0.912) -- cycle;
\draw[blue!80!black,line width=0.80pt] (-0.745,0.067) arc (138.17:159.21:1.000) .. controls (-0.986,-0.379) and (-1.170,-0.473) .. (-1.265,-0.367) arc (221.83:78.17:1.000) .. controls (-0.175,1.250) and (-0.165,1.043) .. (-0.255,0.932) arc (140.79:161.83:1.000) .. controls (-0.475,0.476) and (-0.650,0.173) .. (-0.745,0.067) -- cycle;
\draw[red!80!black,line width=0.80pt] (0.935,-0.245) arc (20.79:41.83:1.000) .. controls (0.650,0.173) and (0.475,0.476) .. (0.430,0.612) arc (378.17:399.21:1.000) .. controls (0.165,1.043) and (0.175,1.250) .. (0.315,1.279) arc (461.83:318.17:1.000) .. controls (1.170,-0.473) and (0.986,-0.379) .. (0.935,-0.245) -- cycle;
\fill (-0.000,-0.554) circle (1.35pt);
\fill (0.480,0.277) circle (1.35pt);
\fill (-1.000,-0.577) circle (1.35pt);
\node[font=\footnotesize] at (0,-2.030) {$\{a,b,b'\}$};
\end{scope}
\begin{scope}[shift={(9.974,-4.751)}]
\draw[black!30,line width=.3pt] (-0.000,-0.600) circle (1.000);
\draw[black!30,line width=.3pt] (0.520,0.300) circle (1.000);
\draw[black!30,line width=.3pt] (-0.520,0.300) circle (1.000);
\draw[black,line width=0.80pt] (-0.745,0.067) arc (138.17:159.21:1.000) .. controls (-0.986,-0.379) and (-1.170,-0.473) .. (-1.265,-0.367) arc (221.83:78.17:1.000) .. controls (-0.175,1.250) and (0.175,1.250) .. (0.315,1.279) arc (461.83:318.17:1.000) .. controls (1.170,-0.473) and (0.986,-0.379) .. (0.935,-0.245) arc (20.79:41.83:1.000) .. controls (0.650,0.173) and (0.475,0.476) .. (0.430,0.612) arc (378.17:399.21:1.000) .. controls (0.165,1.043) and (-0.165,1.043) .. (-0.255,0.932) arc (140.79:161.83:1.000) .. controls (-0.475,0.476) and (-0.650,0.173) .. (-0.745,0.067) -- cycle;
\draw[blue!80!black,line width=0.80pt] (-0.950,-0.912) arc (198.17:341.83:1.000) .. controls (0.995,-0.776) and (0.821,-0.664) .. (0.680,-0.687) arc (279.21:258.17:1.000) .. controls (0.175,-0.650) and (-0.175,-0.650) .. (-0.315,-0.679) arc (281.83:260.79:1.000) .. controls (-0.821,-0.664) and (-0.995,-0.776) .. (-0.950,-0.912) -- cycle;
\draw[red!80!black,line width=0.80pt] (0.160,0.387) arc (80.79:99.21:1.000) .. controls (-0.301,0.364) and (-0.466,0.079) .. (-0.415,-0.055) arc (200.79:219.21:1.000) .. controls (-0.165,-0.443) and (0.165,-0.443) .. (0.255,-0.332) arc (320.79:339.21:1.000) .. controls (0.466,0.079) and (0.301,0.364) .. (0.160,0.387) -- cycle;
\fill (0.000,1.154) circle (1.35pt);
\fill (0.480,0.277) circle (1.35pt);
\fill (-1.000,-0.577) circle (1.35pt);
\node[font=\footnotesize] at (0,-2.030) {$\{a',b,b'\}$};
\end{scope}
\begin{scope}[shift={(13.299,-4.751)}]
\draw[black!30,line width=.3pt] (-0.000,-0.600) circle (1.000);
\draw[black!30,line width=.3pt] (0.520,0.300) circle (1.000);
\draw[black!30,line width=.3pt] (-0.520,0.300) circle (1.000);
\draw[black,line width=0.80pt] (-0.950,-0.912) arc (198.17:341.83:1.000) .. controls (0.995,-0.776) and (1.170,-0.473) .. (1.265,-0.367) arc (318.17:461.83:1.000) .. controls (0.175,1.250) and (0.165,1.043) .. (0.255,0.932) arc (399.21:378.17:1.000) .. controls (0.475,0.476) and (0.301,0.364) .. (0.160,0.387) arc (80.79:99.21:1.000) .. controls (-0.301,0.364) and (-0.475,0.476) .. (-0.430,0.612) arc (161.83:140.79:1.000) .. controls (-0.165,1.043) and (-0.175,1.250) .. (-0.315,1.279) arc (78.17:221.83:1.000) .. controls (-1.170,-0.473) and (-0.995,-0.776) .. (-0.950,-0.912) -- cycle;
\draw[blue!80!black,line width=0.80pt] (-0.745,0.067) arc (138.17:159.21:1.000) .. controls (-0.986,-0.379) and (-0.821,-0.664) .. (-0.680,-0.687) arc (260.79:281.83:1.000) .. controls (-0.175,-0.650) and (-0.165,-0.443) .. (-0.255,-0.332) arc (219.21:200.79:1.000) .. controls (-0.466,0.079) and (-0.650,0.173) .. (-0.745,0.067) -- cycle;
\draw[red!80!black,line width=0.80pt] (0.935,-0.245) arc (20.79:41.83:1.000) .. controls (0.650,0.173) and (0.466,0.079) .. (0.415,-0.055) arc (339.21:320.79:1.000) .. controls (0.165,-0.443) and (0.175,-0.650) .. (0.315,-0.679) arc (258.17:279.21:1.000) .. controls (0.821,-0.664) and (0.986,-0.379) .. (0.935,-0.245) -- cycle;
\fill (-0.000,-0.554) circle (1.35pt);
\fill (-0.480,0.277) circle (1.35pt);
\fill (1.000,-0.577) circle (1.35pt);
\node[font=\footnotesize] at (0,-2.030) {$\{a,c,c'\}$};
\end{scope}
\begin{scope}[shift={(16.623,-4.751)}]
\draw[black!30,line width=.3pt] (-0.000,-0.600) circle (1.000);
\draw[black!30,line width=.3pt] (0.520,0.300) circle (1.000);
\draw[black!30,line width=.3pt] (-0.520,0.300) circle (1.000);
\draw[black,line width=0.80pt] (-0.745,0.067) arc (138.17:159.21:1.000) .. controls (-0.986,-0.379) and (-0.821,-0.664) .. (-0.680,-0.687) arc (260.79:281.83:1.000) .. controls (-0.175,-0.650) and (0.175,-0.650) .. (0.315,-0.679) arc (258.17:279.21:1.000) .. controls (0.821,-0.664) and (0.986,-0.379) .. (0.935,-0.245) arc (20.79:41.83:1.000) .. controls (0.650,0.173) and (0.466,0.079) .. (0.415,-0.055) arc (339.21:320.79:1.000) .. controls (0.165,-0.443) and (-0.165,-0.443) .. (-0.255,-0.332) arc (219.21:200.79:1.000) .. controls (-0.466,0.079) and (-0.650,0.173) .. (-0.745,0.067) -- cycle;
\draw[blue!80!black,line width=0.80pt] (-0.950,-0.912) arc (198.17:341.83:1.000) .. controls (0.995,-0.776) and (1.170,-0.473) .. (1.265,-0.367) arc (318.17:461.83:1.000) .. controls (0.175,1.250) and (-0.175,1.250) .. (-0.315,1.279) arc (78.17:221.83:1.000) .. controls (-1.170,-0.473) and (-0.995,-0.776) .. (-0.950,-0.912) -- cycle;
\draw[red!80!black,line width=0.80pt] (0.160,0.387) arc (80.79:99.21:1.000) .. controls (-0.301,0.364) and (-0.475,0.476) .. (-0.430,0.612) arc (161.83:140.79:1.000) .. controls (-0.165,1.043) and (0.165,1.043) .. (0.255,0.932) arc (399.21:378.17:1.000) .. controls (0.475,0.476) and (0.301,0.364) .. (0.160,0.387) -- cycle;
\fill (0.000,1.154) circle (1.35pt);
\fill (-0.480,0.277) circle (1.35pt);
\fill (1.000,-0.577) circle (1.35pt);
\node[font=\footnotesize] at (0,-2.030) {$\{a',c,c'\}$};
\end{scope}
\node[font=\small] at (8.312,1.769) {the four shaded triangles};
\node[font=\small] at (1.662,-2.982) {the two halves of $D_T$};
\node[font=\small] at (8.312,-2.982) {the two halves of $D_L$};
\node[font=\small] at (14.961,-2.982) {the two halves of $D_M$};
\end{tikzpicture}
\caption{The ten smoothings allowed by the rule \eqref{eq:rule}, in the drawing of Figure~\ref{fig:triangles} (thin lines). The dots are the ends labeled $1$, the vertices of the triangle. Each smoothing consists of three circles, drawn in different colors.}\label{fig:ten}
\end{figure}
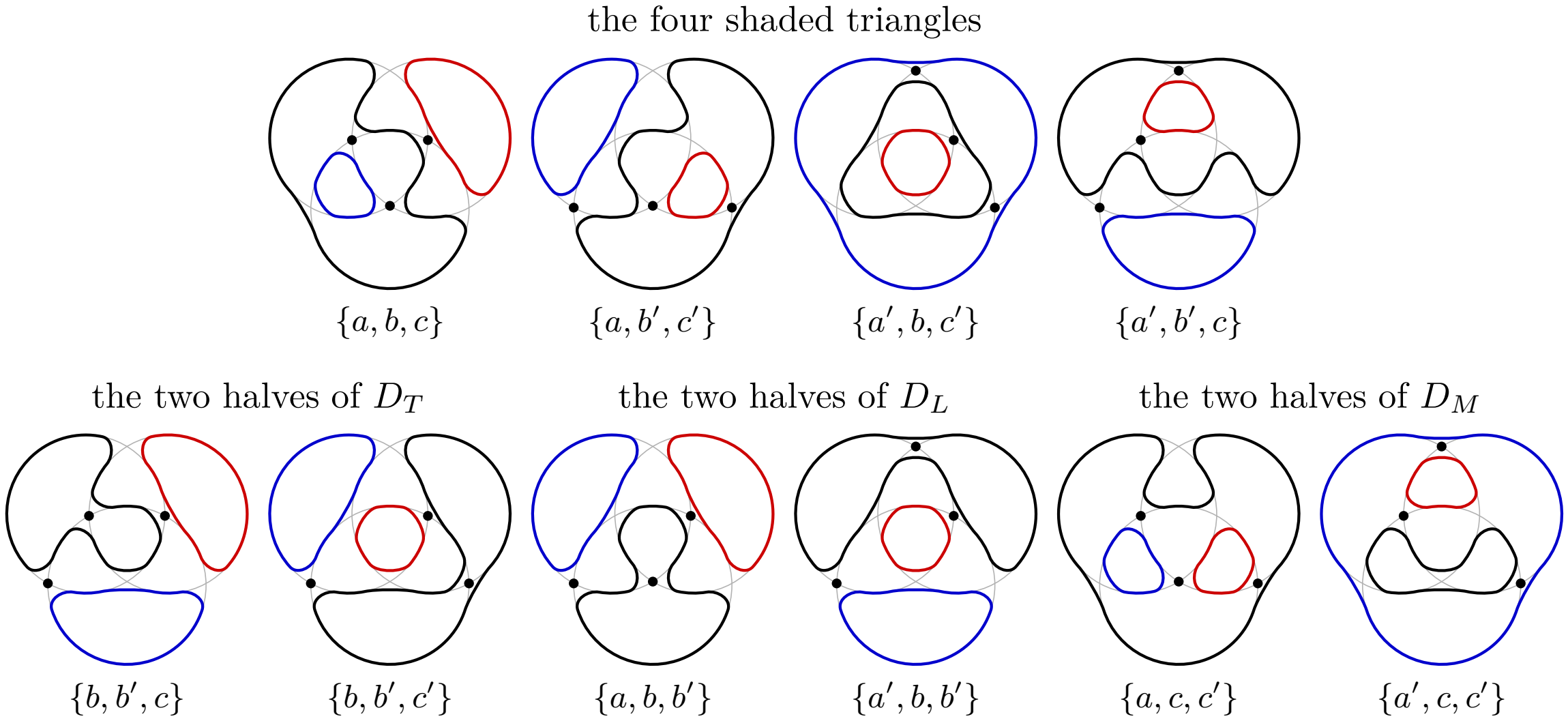

\begin{lemma}\label{lem:oriented}
Orient the three sheets at the triple point in an arbitrary way, and consider the corresponding oriented smoothing on the sphere.
\begin{enumerate}
\item[{\rm (a)}] It consists of three circles: the boundaries of two opposite triangles, and a hexagon formed by the remaining six arcs, compare Figure \ref{fig:3curves} and top row of Figure \ref{fig:ten}.
\item[{\rm (b)}] The set $H$ of its ends labeled $1$ is the set of vertices of a shaded triangle. Each of the four shaded triangles is obtained in this way.
\end{enumerate}
\end{lemma}

\begin{proof}
Orient $T, M, L$ counterclockwise in Figure \ref{fig:triangles}. At each corner of the central triangle and of the outer one, one strand arrives and the other one leaves, so the oriented smoothing rounds the corners of these two triangles. This is the third smoothing in the top row of Figure \ref{fig:ten}, and $H =\{ a', b, c'\}$ by Lemma \ref{lem:shading}. Reversing all three orientations does not change the oriented smoothing, so the other cases are obtained by reversing one of the circles. Reversing $M, L$ or $T$ gives the first, second and fourth smoothing in the top row in the same way.
\end{proof}

In particular, the oriented smoothing has one label $1$ in each pair of opposite ends, and there are four possibilities for it, depending on the orientations of the three sheets.

{\bf The ten triangles.} In addition to the eight triangles on the sphere, we consider triangles in the ball. Each of the disks $D_T,D_M,D_L$ contains two of the three double point lines through the triple point, its {\em diagonals}, and four ends on its boundary circle. We will consider the disk as a quadrilateral with these four vertices. Either one of the two diagonals cuts it into two triangles, which will be called half-disks. For example, the diagonal $B=T\cap L$ cuts $D_T$ into the half-disks with the vertices $\{b,b',c\}$ and $\{b,b',c'\}$. In this way every set of three ends is the set of vertices of exactly one triangle: a triangle on the sphere if it contains one end of each pair, and a half-disk otherwise. 

By requirement \eqref{1} and Lemma~\ref{lem:oriented}, the four shaded triangles have to be allowed. 
We add six half-disks: the two halves of $D_T$ and of $D_L$ cut along their common diagonal B, and the two halves of $D_M$ cut along C, see Figure \ref{fig:triangles}. Their vertices are
\[
B\cup\{c\},\quad B\cup\{c'\},\quad B\cup\{a\},\quad B\cup\{a'\},\quad C\cup\{a\},\quad C\cup\{a'\}.
\]
Our rule at a triple point is
\begin{equation}\label{eq:rule}
\text{$H$ is the set of vertices of one of these ten triangles.}
\end{equation}
The triangles are only used to specify the labels; the disks filling the circles of the smoothing are chosen in Section~\ref{sec:states}. The ten smoothings are shown in Figure~\ref{fig:ten}.

\begin{lemma}\label{lem:ten}
The ten triangles have the following properties.
\begin{enumerate}
\item[{\rm (a)}] For all ten sets $H$ in \eqref{eq:rule}, the smoothing consists of exactly three circles.
\item[{\rm (b)}] Each of the twelve arcs is a side of exactly two of the ten triangles, more specifically a side of a shaded triangle and of a half-disk. The pair $C$ is a side of two of the ten triangles, the pair $B$ is a side of four, and the pair $A$ is not a side of any of the triangles.
\end{enumerate}
\end{lemma}

\begin{proof}
Proof. (a) See Figure \ref{fig:ten}. (b) Each arc is a side of exactly one shaded triangle. An arc of $T$ joins an end of $B$ to an end of $C$, and exactly one of the six half-disks contains both: the half of $D_T$ with that end of C as its third vertex. Similarly an arc of $L$ is a side of one half of $D_L$, and an arc of $M$ of one half of $D_M$. The statements about the pairs $A, B, C$ are read off the list of the six half-disks.
\end{proof}

\begin{remark}
To mention the topological intuition for the combinatorics of the proof, we note that the even incidence property of the triangles is reminiscent of the argument of Conway and Gordon \cite{CG} for intrinsic linking of the complete graph on six vertices. In their setting, the triangles opposite from a given edge form a tetrahedron. Here the ten triangles form a mod-$2$ cycle on the six ends of the double curves.
\end{remark}

The fact that there are three circles allows us to fill them in with three disks, satisfying \eqref{2}. Part (b) is the property in requirement \eqref{3}: when a label $1$ of an allowed smoothing is removed, there are two or four ways to put it back.

\begin{remark}\label{rem:rule}
We comment on the choice of the rule. Among the twenty sets of three ends, the smoothing has three circles for the ten sets of \eqref{eq:rule} and for the two halves $A\cup\{c\}$, $A\cup\{c'\}$ of $D_M$ cut along its other diagonal, by the proof of Lemma~\ref{lem:ten}. The other eight sets give a single circle. 
It follows that the rule is determined by the requirements \eqref{1}-\eqref{3}, up to the choice of the diagonal of $D_M$.  We chose the diagonal $C$, which omits the two sets containing $A$. The other choice interchanges the roles of $A$ and $C$, and the arguments of Section \ref{sec:path} apply to it as well.
\end{remark}

\begin{remark}
Note that Bar-Natan's gluing the domain and the range tangle disks in the ten downward arrows in the Reidemeister III proof \cite[Figure 9]{BN} give the same choices of smoothings.
\end{remark}

\subsection{Resolving the double curves}\label{sec:states}
A {\em state} $s$ is a choice of one of the two smoothings along each double interval and along each double circle of $\pi(F)$, subject to two conditions: at the ends on $\partial B^3$ and at the branch points it gives the smoothings fixed in Section~\ref{sec:fixed}, and at each triple point the set $H$ of ends labeled $1$ satisfies the rule \eqref{eq:rule}. Here a smoothing along a double interval is a product along the interval. So by Lemma~\ref{lem:ends} a state is specified by the labels at the ends of the double intervals, which have to be complementary at the two ends of each interval, and by the choice of a smoothing along each double circle. The oriented smoothing with respect to the orientation of $F$ is a state; at the triple points this follows from Lemma~\ref{lem:oriented}. It will be denoted $s_0$.

\begin{lemma}\label{lem:resolution}
Let $s$ be a state. In any given neighborhood of $\Delta$ the projection $\pi(F)$ can be resolved to a smooth properly embedded surface $\Sigma_s\subset B^3$, which coincides with $\pi(F)$ outside this neighborhood, such that
\begin{equation}\label{eq:chi}
\partial\Sigma_s=C(D),\qquad \chi(\Sigma_s)=\chi(F)+w .
\end{equation}
\end{lemma}

\begin{proof}
Consider small balls around the triple points and the branch points, in the given neighborhood of each double point interval and circle replace the two sheets of $\pi(F)$ by the two strips of the smoothing given by $s$; by
Lemma~\ref{lem:ends} this is a product along the tube, and on $\partial B^3$ it gives $C(D)$.
In the ball at a branch point use the disks or the annulus of Section~\ref{sec:fixed}. At a
triple point the smoothing consists of three disjoint circles on the small sphere by
Lemma~\ref{lem:ten}, and they bound disjoint disks in the ball. This defines $\Sigma_s$. It is
obtained from $F^\circ$ by cutting along the lifts of the double curves and regluing along the
strips, which does not change the Euler characteristic, and then adding the pieces in the
balls. Compared with $F$, three disks replace three disks at a triple point, two disks replace
one at a positive branch point, and an annulus replaces a disk at a negative one. Hence
$\chi(\Sigma_s)=\chi(F)+b_+-b_-=\chi(F)+w$ by Lemma~\ref{lem:ends}.
\end{proof}

By Lemma~\ref{lem:resolution}, to prove Theorem~\ref{thm:resolution} it remains to find a state $s$ for which $\Sigma_s$ has no closed components, that is every component of $\Sigma_s$ meets $\partial B^3$. This is the subject of the next seciton.

\section{Changing a surface smoothing by saddle moves}\label{sec:path}

The resolution $\Sigma_{s_0}$ given by the oriented smoothing may have closed components. For example, if a finger move is performed on one sheet through another sheet, the oriented smoothing along the resulting double circle may result in a $2$-sphere component. Changing a smoothing in a disk transverse to a double point curve is a saddle move, but the smoothings along the double intervals cannot be changed independently, because of the rule at the triple points. 

We will count pairs $(s,\alpha)$, where $s$ is a state and $\alpha$ is an auxiliary choice of orientations of the faces, satisfying conditions (i) and (ii) below and matching across the smoothing strips of $s$. We do not require these orientations to extend across the annuli at negative branch points.
For a fixed state, the number of such choices is either zero or $2^q$, where $q$ is the number of closed components of $\Sigma_s$, see Lemma \ref{lem:arrows}. For a fixed $\alpha$ other than the original orientation, the number of states is even (Lemma \ref{lem:parity}). This is the main step; it follows a saddle as it moves along the double curves and through the triple points. The original orientation occurs only for $s_0$. So the number of pairs is odd, and therefore some state has no closed components.

\subsection{Orientations of the faces}\label{sec:arrows}
We start by cutting $F^\circ$ along the two lifts of every double interval and of every double circle. The components of the resulting surface are called {\em faces}. For every state $s$ the surface $\Sigma_s$ of Lemma~\ref{lem:resolution} is the union of the faces, glued along the rectangles of the smoothings, and of the disks and the annuli in the small balls.

A {\em choice of arrows} $\alpha$ gives each face either the orientation of $F$ or the opposite one; in the latter case the face is called {\em reversed}. (Here the term ``arrow'' is used as a synonym of orientations; on boundary curves and on intersection curves of the surface with a normal disk the orientations are indeed given by arrows.)  We require that
\begin{enumerate}
\item[(i)] the orientation of each face meeting $K$ is left intact, and
\item[(ii)] at each negative branch point, the two arcs of the figure eight lie in faces which are either both reversed or both preserved.
\end{enumerate}
The {\em original arrows} $\alpha_0$ are given by the original orientation of $F$ on all faces.

Fix a direction along a double curve. In a disk fiber of its normal bundle we orient
each of the four rays at the crossing so that the vector pointing in the chosen
direction, followed by the tangent vector to the ray, gives the orientation $\alpha$ of
the face containing the ray, as in the proof of Lemma \ref{lem:ends}. This gives an arrow on
each ray, pointing towards the crossing or away from it (see the picture on the right in
Figure~2 for an example). The arrows are the same in every fiber, and reversing the
direction along the curve reverses all four of them, so the definitions below do not
depend on this choice. For $\alpha_0$ the two rays of each strand are oriented coherently.
A smoothing along a double curve is {\em compatible} with $\alpha$ if each of its two arcs joins an incoming ray to an outgoing one, in other words the orientations of the faces match along both strips of the smoothing. A double curve, and each of its ends, is {\em free} if both smoothings along it are compatible. A state $s$ is compatible with $\alpha$ if all its smoothings are; then $(s,\alpha)$ is called a {\em compatible pair}.

\begin{lemma}\label{lem:free}
Consider a choice of arrows $\alpha$; the statements below apply to arrows in a normal disk to a double interval or a double circle.
\begin{enumerate}
\item[{\rm (a)}] Along each double curve one of the following holds. The arrows {\em pass through} the crossing: each strand has an incoming and an outgoing ray; then exactly one smoothing is compatible. The arrows {\em alternate} around the crossing, as on the right in Figure~\ref{fig:smooth}; then the double curve is free. Otherwise no smoothing is compatible.
\item[{\rm (b)}] At the ends on $\partial B^3$ and at the negative branch points the arrows pass through, and the compatible smoothing is the one fixed in Section~\ref{sec:fixed}. At a positive branch point the fixed smoothing, which has label $0$, is compatible.
\item[{\rm (c)}] The arrows pass through along every double curve if and only if $\alpha=\alpha_0$, and the only state compatible with $\alpha_0$ is $s_0$.
\end{enumerate}
\end{lemma}

\begin{proof}
(a) The arcs of a smoothing join rays which are next to each other. So a compatible smoothing exists only if two of the rays are incoming and two are outgoing. If the incoming rays are next to each other, they lie on different strands, the arrows pass through, and the compatible smoothing joins each incoming ray to the outgoing ray next to it. If they are opposite, the arrows alternate and both smoothings are compatible.

(b) The rays at a crossing of $D$ lie in faces meeting $K$, which are not reversed by (i). At a branch point each arc of the figure eight lies in one face and contains one ray of each strand. At a negative branch point, by (ii), either all four rays are reversed or none. In these cases the arrows pass through, as the original arrows do, and the compatible smoothing is the oriented smoothing of $F$, which is the fixed one. At a positive branch point the same holds unless exactly one of the two arcs is reversed; then the arrows alternate and both smoothings are compatible.

(c) For $\alpha_0$ the compatible smoothing along each double curve is the oriented one, so the only compatible state is $s_0$. Conversely, the arrows pass through on a strand if and only if the faces on the two sides of the corresponding lift of the double curve are both reversed or both not reversed. If this holds for all lifts then, since $F^\circ$ is connected, either all faces are reversed or none, and by (i) none.
\end{proof}

\begin{lemma}\label{lem:arrows}
Let $s$ be a state, and let $q$ be the number of closed components of $\Sigma_s$. Then the number of choices of arrows compatible with $s$ is either zero or $2^q$.
\end{lemma}

\begin{proof}
Let $\alpha$ and $\alpha'$ be compatible with $s$. On two faces joined along a strip they either agree on both or differ on both, and by (ii) the same holds for the two faces containing the arcs of the figure eight at a negative branch point, which lie on the two boundary circles of the annulus. A disk in a small ball (around a triple point) is attached along a single circle, which passes through faces joined along strips. So the faces on which $\alpha$ and $\alpha'$ differ are the faces contained in some components of $\Sigma_s$, and by (i) these components are closed. Conversely, reversing all faces in a closed component of $\Sigma_s$ preserves (i), (ii) and the compatibility with $s$, for the same reasons. Hence, if some choice of arrows is compatible with $s$, there are exactly $2^q$ of them.
\end{proof}

\subsection{Passing a triple point}\label{sec:passing}
Consider the sphere around a triple point, and let the arrows be arbitrary orientations of the twelve arcs on it. Compatible smoothings and free ends are defined as above; a smoothing of all six crossings is compatible with the arrows if and only if each of its circles is coherently oriented. As in Section \ref{sec:local}, we identify a smoothing of the six crossings with the set of ends labeled $1$. Let $E$ be a set of two ends such that the smoothing with labels $1$ exactly at the ends of $E$ is compatible with the arrows. An end $y \notin E$ is called a {\em completion} of $E$ if $E \cup \{ y\}$ satisfies the rule \eqref{eq:rule} and the smoothing with labels $1$ exactly at $E \cup \{ y\}$ is compatible with the arrows. Such an end is free, because both the $0$- and the $1$-smoothing at $y$ are compatible with the arrows  by assumption.

\begin{lemma}\label{lem:completions}
The number of completions of $E$ is even. More precisely:
\begin{enumerate}
\item[{\rm (a)}] If $E\neq B$, every end $y\notin E$ such that $E\cup\{y\}$ satisfies \eqref{eq:rule} is a completion. There are two such ends if $E$ is a side of one of the ten triangles, and none otherwise.
\item[{\rm (b)}] If $E=B$, the completions are the ends $y$ on the circle $M$ at which the arrows reverse along $M$, that is the two rays of $M$ at $y$ are both incoming or both outgoing.
\end{enumerate}
\end{lemma}

\begin{proof}
We use the following observation: if a compatible smoothing is changed at an end $y$, and this splits one of its circles in two, then the new smoothing is compatible. Indeed, the circle is coherently oriented, the two arcs at $y$ cut it into two directed paths, and each arc of the new smoothing at $y$ joins the last ray of one of these paths to its first ray.

(a) The set $E$ differs at two ends either from $B$ or from $A\cup C$. By Lemma~\ref{lem:shading} the circles of these two smoothings are the boundaries of the four triangles of one shade, and the two arcs at an end lie on the two triangles of this shade which meet there. Two triangles of the same shade have only one common vertex, so each of the two changes joins two different circles, and the smoothing $E$ has two circles. If $E\cup\{y\}$ satisfies \eqref{eq:rule}, its smoothing has three circles by Lemma~\ref{lem:ten}. So the change at $y$ splits a circle in two, and $y$ is a completion. The number of such ends is the number of triangles among the ten which have the side $E$, and it is two or zero by Lemma~\ref{lem:ten}.

(b) The set $B\cup\{y\}$ satisfies \eqref{eq:rule} for each of the four ends $y$ on $M$, so $y$ is a completion if and only if it is free. Since the smoothing $B$ is compatible, two of the rays at $y$ are incoming and two are outgoing.
At an end $y$ on $M$, the two arcs of $M$ which meet at $y$ give two opposite rays of the crossing. So $y$ is free if and only if these two arcs are both directed towards $y$ or both away from $y$, that is, the arrow along $M$ reverses at $y$.  Going once around $M$, the arrows reverse an even number of times.
\end{proof}

\subsection{Counting the compatible states}\label{sec:saddle}
We continue the analysis of the projection $\pi(F)$. The geometric meaning of the next lemma is described in Remark~\ref{rem:saddle}.

\begin{lemma}\label{lem:parity}
Let $\alpha$ be a choice of arrows for which some double curve is free. Then the number $N$ of states compatible with $\alpha$ is even.
\end{lemma}

\begin{proof}
We may assume that $N>0$, so by Lemma~\ref{lem:free} the arrows pass through or alternate along each double curve. If a double circle is free, changing the smoothing along it is an involution without fixed points on the set of states compatible with $\alpha$. Otherwise these states coincide along the double circles, and there is a free double interval $e$.

We consider assignments of a label $0$ or $1$ to each end of each double interval which are {\em admissible}: the restriction is that at each end which is {\em not free} the label is the same as for the compatible smoothing, and at the ends on $\partial B^3$ and at the branch points it is the label fixed in Section~\ref{sec:fixed}. By Lemma~\ref{lem:free}(b) a free end labeled $1$ by an admissible assignment lies on the sphere around a triple point, and by Lemma~\ref{lem:ends} an admissible assignment has complementary labels at the two ends of every interval which is not free. The states compatible with $\alpha$ are the admissible assignments which have complementary labels at the two ends of every interval and satisfy the rule \eqref{eq:rule} on the sphere around every triple point.

Fix a free double interval $e$ for the remainder of the proof. To motivate the following definition, we start with a compatible state and change the (unique) label $1$ on $e$ to $0$. Then $e$ has labels $00$, and the sphere containing this end has only two ends labeled $1$. If the corresponding pair has a completion at an end of another interval $f$ (as opposed to another end of $e$), completing it there gives $f$ labels $11$. Changing the label at the other end of $f$ to $0$ restores complementary labels on $f$ and transfers the deficiency to the sphere at that end. In this way the deficient sphere may move away from $e$, while the labels $00$ on $e$ remain unchanged.

Let $\mathcal M$ be the set of admissible assignments $\mu$ which have label $0$ at both ends of the fixed interval $e$ and complementary labels at the two ends of every other interval, and which satisfy \eqref{eq:rule} on all these spheres except one, where exactly two ends are labeled $1$. Denote this sphere by $Q_\mu$ and this pair of ends by $E_\mu$; since $\mu$ is admissible, the smoothing $E_\mu$ is compatible with the arrows on $Q_\mu$. Let $\mathcal P$ be the set of pairs $(\mu,y)$, where $\mu\in\mathcal M$ and $y$ is a completion of $E_\mu$. By Lemma~\ref{lem:completions} the number of these pairs is even.

Given $(\mu,y)\in\mathcal P$, let $\lambda$ be obtained from $\mu$ by changing the label at $y$ to $1$. It is admissible, since $y$ is a free end on $Q_\mu$, and it satisfies \eqref{eq:rule} on all spheres. There are two cases:
\begin{enumerate}
\item[(1)] $y$ is an end of $e$; then $\lambda$ has complementary labels at the two ends of every interval, so it is a state compatible with $\alpha$;
\item[(2)] $y$ is an end of another interval $f$; then $\lambda$ has label $0$ at both ends of $e$, label $1$ at both ends of $f$, and complementary labels at the two ends of every other interval.
\end{enumerate}
Conversely, let $\lambda$ be an admissible assignment which satisfies \eqref{eq:rule} on all spheres and has the form described in (1) or in (2), and let $y$ be an end of $e$, respectively of $f$, which is labeled $1$. The interval $e$ is free, and so is $f$ in case (2), since its ends have equal labels. So $y$ is a free end labeled $1$, and it lies on the sphere $Q$ around a triple point. Changing the label at $y$ to $0$ gives an assignment $\mu\in\mathcal M$ with $Q_\mu=Q$, and $y$ is a completion of $E_\mu$. There is one such end $y$ in case (1), and there are two in case (2), also when both ends of $f$ lie on the same sphere. So each state compatible with $\alpha$ is obtained from exactly one pair in $\mathcal P$, and each assignment as in (2) from exactly two. Therefore $N$ has the same parity as the number of pairs in $\mathcal P$, which is even.
\end{proof}

\subsection{Proof of Theorem~\ref{thm:resolution}}\label{sec:proof}
The proof follows from counting the compatible pairs $(s,\alpha)$ in two ways. First fix $\alpha$. If some double curve is free, the number of states compatible with $\alpha$ is even by Lemma~\ref{lem:parity}. If no double curve is free and some state is compatible with $\alpha$, then by Lemma~\ref{lem:free} the arrows pass through along every double curve, so $\alpha=\alpha_0$ and the only compatible state is $s_0$. Thus the total number of compatible pairs is odd.

Now fix $s$. By Lemma~\ref{lem:arrows} the number of choices of arrows compatible with $s$ is zero or $2^q$, where $q$ is the number of closed components of $\Sigma_s$, and it is odd only if $q=0$. Therefore there is a state $s$ for which every component of $\Sigma_s$ meets $\partial B^3$. Together with Lemma~\ref{lem:resolution} this proves Theorem~\ref{thm:resolution}, and therefore also Theorem~\ref{thm:main}. \qed

\begin{remark}[The moving saddle]\label{rem:saddle}
If the labels at the two ends of a double interval are equal, the smoothings $uv=\pm\epsilon$ near its ends are interpolated by the embedded surface $uv=\epsilon t$, where $u,v$ are transverse coordinates and $t\in[-1,1]$ is a coordinate along the interval; the coordinate $t$ has a single saddle point on it. So an assignment as in case (2) of the proof of Lemma~\ref{lem:parity} gives an embedded surface with two saddles, on $e$ and on $f$, and the two pairs in $\mathcal P$ which give rise to it correspond to moving the second saddle to one or the other end of $f$. When the saddle arrives at a triple point, it changes the incoming label $1$ to $0$, giving the pair $E_\mu$. Each other completion puts the saddle on an outgoing interval, with the same curves on a slightly larger sphere. Thus the passage of the saddle through the triple point is a replacement in a ball with the boundary fixed. If the completions of each pair $E_\mu$ are matched in pairs, the saddle can be followed from $e$ along the double intervals and through the triple points until it returns to $e$; this joins the states compatible with $\alpha$ in pairs.
\end{remark}

\section{Where the genus is located}\label{sec:genus}
The proof of Theorem~\ref{thm:resolution} uses the surface $F$ only near the lifts of the double curves. This gives the following refinement of Theorem~\ref{thm:main}, which extends the observation of Section~\ref{structure of the critical set} to arbitrary projections.

Let $F\subset\R^4_+$ be a surface as in Section~\ref{sec:projections}, with a generic projection $\pi$, and let $D$ be any diagram of $K$; it is not assumed that $D=\pi(K)$. The lifts of the double curves form a graph $\pi^{-1}(\Delta)$ in $F$. Let $\Gamma$ be the connected component of $K\cup\pi^{-1}(\Delta)$ which contains $K$, and let $N$ be a regular neighborhood of $\Gamma$ in $F$. It is a connected subsurface of $F$, so $g(N)\le g(F)$.

\begin{theorem}\label{thm:filling}
For every diagram $D$ of $K$, independently of the chosen projection,
\[
2g(N)\ge w(D)-r(D)+1 .
\]
If equality holds in \eqref{eq:embedded} for $F$ and some diagram of
$K$, then for every such projection the components of
$\overline{F\smallsetminus N}$ are disks.
\end{theorem}

\begin{proof}[Proof of Theorem~\ref{thm:filling}]
First suppose that $D=\pi(K)$. Choose the neighborhood $N$ sufficiently small so that it meets $\pi^{-1}(\Delta)$ only in $\Gamma$. Then the curves $\Lambda=\partial N\smallsetminus K$ are disjoint from $\pi^{-1}(\Delta)$, so $\pi$ embeds them in the complement of the image of the rest of $N$. The restriction of $\pi$ to $N$ is again a generic map. Its singular set $\Delta_0\subset\Delta$ consists of the points with at least two preimages in $N$ and of the branch points in $\pi(N)$, and it contains the double intervals ending at the crossings of $D$, since their lifts start on $K$. Sections~\ref{sec:local} and~\ref{sec:path} apply to $N$ and $\Delta_0$ in place of $F$ and $\Delta$: the arguments are local near the lifts of the double curves, except that they use the connectedness of the surface and the faces meeting $K$. The only difference is that the resolutions $\Sigma_s$ have the additional boundary $\pi(\Lambda)$, so in Lemma~\ref{lem:arrows} and in Section~\ref{sec:proof} the closed components are replaced by the components which are disjoint from $\partial B^3$. We get a state $s$ for which $\Sigma_s$ is an embedded surface with
\[
\partial\Sigma_s=C(D)\sqcup\pi(\Lambda),\qquad \chi(\Sigma_s)=\chi(N)+w ,
\]
and every component of $\Sigma_s$ contains a circle of $C(D)$. So $\Sigma_s$ has at most $r$ components. A connected surface with $k$ boundary circles has Euler characteristic at most $2-k$. Therefore, if $\Lambda$ consists of $\lambda$ circles,
\[
1-2g(P_0)-\lambda+w=\chi(\Sigma_s)\le 2r-(r+\lambda),
\]
which is the claim.

In general let $D'=\pi(K)$. Move $F$ into the half-space $x_1\ge1$ by a translation, and attach to it a collar in the region $0\le x_1\le1$: the trace of an isotopy from a knot with the diagram $D$ to $K$. The result is a surface $F'$ of the same genus, bounded by a knot isotopic to $K$, whose projection is generic and induces $D$. Its singular set is the union of $\Delta$ and of the singular set of the projection of the collar. A lift of a double curve in $F$ which is connected to the new boundary through lifts of double curves in $F'$ is connected to $K$ already in $F$, since the collar meets $F$ only in $K$. So the surface $N'$ defined for $F'$ is contained in the union of the collar and of $N$, which has the same genus as $N$. By the first case, $2g(N)\ge2g(N')\ge w-r+1$.
\end{proof}

\section{Immersed surfaces}\label{sec:immersed}
Let $F$ be a compact connected oriented surface with a smooth proper immersion in ${\mathbb R}^4_+$ which is an embedding near the boundary $K$, and whose only singularities are transverse double points in the interior: $p_+$ positive and $p_-$ negative ones.

\begin{theorem}\label{thm:immersed}
For every such immersed surface $F$ and every diagram $D$ of $K$,
\[
2g(F)+2p_+\;\ge\; w-r+1 .
\]
\end{theorem}

\begin{proof}
For a generic projection the image of each double point $x$ of the immersion lies on a double curve and on no other sheet, and the two sheets exchange their heights there. On a small sphere around $\pi(x)$ the two sheets give two circles with two crossings. These are ends of double intervals, and both of them have the sign of the double point, since the diagram on the sphere is a diagram of the link of the two sheets at $x$, whose linking number is this sign. Hence $b_+-b_-+2p_+-2p_-=w$, as in Lemma~\ref{lem:ends}. A double point is treated as a pair of branch points of the same sign. Fix the oriented smoothing at its two ends; it consists of two circles on the sphere. Fill them by two disjoint disks if the double point is positive, and join them by an annulus if it is negative. In (ii) require in addition that at a negative double point the four arcs on the sphere lie in faces which are either all reversed or all not reversed. 
At a negative double point the arrows therefore pass through both crossings. At a positive double point both fixed labels are $0$. The prescribed smoothings there need not be compatible with every choice of arrows, but incompatible choices contribute no states and are therefore excluded by the assumption $N>0$ in the proof of Lemma \ref{lem:parity}. Thus the arguments of Section 4 apply without changes.
Two disks replace two disks at a positive double point and an annulus replaces two disks at a negative one, so $\chi(\Sigma_s)=\chi(F)+b_+-b_--2p_-=\chi(F)+w-2p_+$, and the inequality follows as in \eqref{eq:short}.
\end{proof}

\begin{corollary}\label{cor:kinks}
Let $K$ be a positive knot and $S$ the canonical Seifert surface of a positive diagram. Then every immersed disk bounded by $K$ in the $4$-ball has at least $g(S)$ positive double points. In particular the unknotting number satisfies $u(K)\ge g(S)$.
\end{corollary}

Indeed, a sequence of crossing changes from $K$ to the unknot gives an immersed disk with one double point for each crossing change. Bohr \cite[Theorem 1]{Bohr} proved Theorem \ref{thm:immersed} for closed braid diagrams. 
For a knot represented by a positive braid on $n$ strands with $b$ crossings, Boileau and Weber \cite[p. 189]{BW} give the upper bound $u(K)\leq (b-n+1)/2$. Corollary \ref{cor:kinks} gives the reverse inequality. For algebraic knots this quantity is the genus of the Milnor fiber \cite{BW}, answering Milnor’s question \cite[p. 92]{Milnor}.
For $T_{p,q}$ this gives $u(T_{p,q})=(p-1)(q-1)/2$ \cite{KM1}.

\section{An exotic \texorpdfstring{$\R^4$}{R4}}\label{sec:applications}
As an application of Theorem \ref{thm:main} we include a well-known construction of an exotic $\R^4$.
Let $J$ be the untwisted positive  Whitehead double of the right-handed trefoil, and let $X$ be the zero trace, i.e. the smooth $4$-manifold obtained by attaching a $2$-handle to $B^4$ along $J$ with framing zero.

\begin{theorem}\label{thm:exotic}
There is a smooth $4$-manifold which is homeomorphic to $\R^4$ and contains $X$ as a smooth compact submanifold, and it is not diffeomorphic to $\R^4$.
\end{theorem}

\begin{proof}
The Alexander polynomial of $J$ is one, so $J$ bounds a locally flat disk by Freedman's theorem \cite[11.7B]{FQ}. On the other hand, Rudolph \cite{Ru93} showed that $J$ is strongly quasipositive: it is the closure of a braid which is a product of positive bands, that is of conjugates $(\sigma_i\cdots\sigma_{k-2})\sigma_{k-1}(\sigma_i\cdots\sigma_{k-2})^{-1}$ of the standard generators, and the corresponding Seifert surface has genus one. For $n$ strands there are $n+1$ bands, and the closed braid diagram has $r=n$ and $w=n+1$. By Theorem~\ref{thm:main} every smooth surface in $B^4$ bounded by $J$ has genus at least one.

The rest of the construction is due to Gompf \cite{Gompf}. Using a locally flat disk bounded by $J$, embed $X$ topologically in $S^4$ with a collar on its boundary, and remove a point of the complement. By Quinn's theorem \cite{Quinn}, \cite[8.2]{FQ}, see also \cite[Theorem 9.1]{FNOP}, the smooth structure on a collar of $\partial X$ extends over the complement, which is a connected non-compact $4$-manifold. The result is a smooth manifold homeomorphic to $\R^4$ which contains $X$ smoothly. If it were diffeomorphic to $\R^4$, then $X$ would embed smoothly in $S^4$, and $J$ would be smoothly slice.
\end{proof}

The existence of exotic smooth structures on $\R^4$ was first derived from Freedman's work \cite{F82} together with Donaldson's theorem \cite{Donaldson}. Rasmussen's invariant gave a proof which does not use gauge theory \cite{Ras}; in the argument above this role is played by Theorem \ref{thm:main}.

\end{document}